\documentclass[11pt]{amsart}
\usepackage{amssymb,amsmath}

\usepackage[backend=biber,
isbn=false,
doi=false,
maxbibnames=5,
giveninits=true,
style=alphabetic,
citestyle=alphabetic]{biblatex}
\usepackage{url}
\renewbibmacro{in:}{}
\bibliography{elliptic_gklo.bib}

\numberwithin{equation}{section}

\newtheorem{Corollary}{Corollary}[section]
\newtheorem{Lemma}[Corollary]{Lemma}
\newtheorem{Proposition}[Corollary]{Proposition}
\newtheorem{Theorem}[Corollary]{Theorem}

\theoremstyle{definition}
\newtheorem{Remark}[Corollary]{Remark}
\newtheorem{Example}[Corollary]{Example}

\usepackage{xcolor}
\definecolor{e-mail}{rgb}{0,.40,.80}
\definecolor{reference}{rgb}{0,.40,.80}
\definecolor{citation}{rgb}{0,.40,.80}

\usepackage[colorlinks=true,
linkcolor=reference,
citecolor=citation,
urlcolor=e-mail]{hyperref}
\usepackage[capitalize]{cleveref}

\newcommand{\g}{\mathfrak{g}}
\newcommand{\h}{\mathfrak{h}}

\newcommand{\fb}{\mathfrak{b}}
\newcommand{\fn}{\mathfrak{n}}

\newcommand{\cA}{\mathcal{A}}
\newcommand{\cE}{\mathcal{E}}

\newcommand{\cM}{\mathcal{M}}
\newcommand{\cK}{\mathcal{K}}
\newcommand{\cL}{\mathcal{L}}
\newcommand{\cF}{\mathcal{F}}
\newcommand{\cV}{\mathcal{V}}
\newcommand{\cO}{\mathcal{O}}

\newcommand{\bw}{\mathbf{w}}
\newcommand{\bu}{\mathbf{u}}
\newcommand{\bI}{\mathbf{I}}
\newcommand{\bF}{\mathbf{F}}
\newcommand{\br}{\mathbf{r}}

\newcommand{\Res}{\operatorname{Res}}

\newcommand{\rd}{\mathrm{d}}

\newcommand{\End}{\mathrm{End}}
\newcommand{\RHS}{\mathrm{RHS}}
\newcommand{\der}{\mathrm{der}}

\newcommand{\mrM}{M^{\circ}}

\newcommand{\C}{\mathbb{C}}
\newcommand{\bZ}{\mathbb{Z}}

\newcommand{\elbinom}[2]{\left[ \begin{array}{c} #1 \\ #2 \end{array} \right]}

\newcommand{\xx}{x}

\begin{document}
	
\title{Elliptic GKLO homomorphism: unshifted case}
\address{Faculty of Mathematics, ISTA \newline
	Am Campus 1, 3400 Klosterneuburg, Austria}
\email{artem.kalmykov@ista.ac.at}
\author{Artem Kalmykov}

\begin{abstract}
    In this paper, we introduce a homomorphism from the elliptic quantum group of a simple Lie algebra to the algebra of difference operators, an elliptic version of the Gerasimov-Kharchev-Lebedev-Oblezin map for Yangians and quantum affine algebras. We relate its classical limit to the Poisson structure on Feigin-Odesskii moduli spaces of Borel structures on bundles on elliptic curves. 
\end{abstract}

\maketitle

\section*{Introduction}

In \cite{GKLO2005}, the authors introduced a homomorphism from the Yangian of a simple Lie algebra to an algebra of difference operators generalizing, on the one hand, Gelfand-Tsetlin formulas for representations of $\mathfrak{gl}_N$, on the other hand, Sklyanin's separation of variables for quantum Toda lattice \cite{GKL2004}; we call it the (rational) \emph{GKLO homomorphism}. They also related its classical limit to the Poisson structure on the moduli space of monopoles. Later, the authors defined its trigonometric version for quantum affine algebras in \cite{GKLO2005quantum}.

The rational GKLO homomorphism was generalized to \emph{shifted} Yangians for dominant shifts in \cite{KWWY2014}. In \cite{BFN2019}, it was further defined for arbitrary shifts and interpreted in geometric terms as the (cohomological) \emph{Coulomb branch} of certain quiver gauge theories and as a quantization of generalized slices in the affine Grassmannian. The trigonometric counterpart of these results was studied in \cite{FT2019}. An analogous interpretation of the rational GKLO homomorphism for non-simply-laced Lie algebras can be found in \cite{NW2023}. 

In this paper, we propose an elliptic version of the results of the original paper \cite{GKLO2005}. Namely, we construct a homomorphism from the (slightly modified) \emph{unshifted} elliptic quantum group defined in \cite{GTL2017} to the ring of difference operators whose rational limit (up to normalizations) coincides with the rational GKLO map, see Theorem~\ref{thm:main}. We also relate its classical limit to the Poisson structure on elliptic \emph{Feigin-Odesskii moduli spaces} introduced in \cite{FO1995} and studied in \cite{FMP2023}: namely, we generalize the Poisson structure calculations of \emph{loc. cit.} to non-simply-laced types and compare them with the formulas of the elliptic GKLO homomorphism, see Theorem~\ref{thm:poisson}. We adopt the approach of \cite{FKMM1999}.

The main technical part of the work lies in the elliptic Serre relation. As we argue in Remark~\ref{remark:elliptic_serre_makes_sense}, the version of \cite{GTL2017} does not hold for the elliptic GKLO homomorphism. We propose a modified version (\hyperref[serre_relations]{EQ6}) of the elliptic Serre relation and show that it holds for this representation; as we argue in the same remark, such a modification seems natural.  

\subsection*{Future directions.} A natural further step would be to generalize it to the shifted setting. From the geometric perspective of elliptic Coulomb branches \cite{FMP2023}, it should exist; however, so far, not only a formal definition of a shifted elliptic quantum group is not available, but we also do not know about any potential candidates for representations of such (in contrast to the rational case, where the Lax formulation of quantum Toda lattice was known for a long time \cite{Sklyanin1985}). We propose a potential solution in Remark~\ref{remark:balancing} which works in the elliptic GKLO setting, but we do not know if it is meaningful in general.

Another potential direction is to relate those formulas to elliptic Coulomb branches. As far as we know, there is no rigorous definition of the latter (see \cite[Section 4]{FMP2023}); however, once established, such a relation should be obvious, being just the localization formula in equivariant elliptic cohomology. See also \cite{Webster2026}.

Finally, it would be interesting to refine the results of Section~\ref{sect:poisson} and relate the elliptic GKLO homomorphism to a quantization of elliptic versions of the generalized slices in the affine Grassmannian, akin to the rational case of \cite{BFN2019}. 

\subsection*{Organization of the paper.} In Section~\ref{sect:elliptic_functions}, we introduce the necessary facts and technical results about elliptic functions. In Section~\ref{sect:elliptic_quantum_group_gklo}, we recall the definition of an elliptic quantum group \cite{GTL2017} with the aforementioned modification and define its representation in difference operators. In Section~\ref{sect:proof_of_main}, we prove Theorem~\ref{thm:main}. In Section~\ref{sect:poisson}, we calculate the Poisson bracket on Feigin-Odesskii moduli spaces for an arbitrary finite type and relate it to the classical limit of elliptic GKLO formulas in Theorem~\ref{thm:poisson}. In Appendix~\ref{sect:serre_attempt}, we prove the elliptic Serre relation for the elliptic GKLO homomorphism.

\subsection*{Acknowledgements. } We would like to thank Michael Finkelberg and Valerio Toledano-Laredo for comments on the first draft of the paper. This work is supported by ERC grant ViaFiPoS, with grant ID 101199663\footnote{Funded by the European Union. Views and opinions expressed are however those of the author(s) only and do not necessarily reflect those of the European Union or the European Research Council Executive Agency. Neither the European Union nor the granting authority can be held responsible for them.}.

\subsection*{AI disclosure.} AI tools (Claude, Codex) were used extensively in preparation of this paper. The content was written by the author and I take full responsibility for it. 

\section{Elliptic functions}\label{sect:elliptic_functions}
In this section, we recollect some necessary facts about elliptic functions and show certain technical statements about them.

Let $\tau \in \C$ with $\mathrm{Im}(\tau)>0$. Denote by $\Lambda_{\tau} = \bZ + \bZ \tau \subset \C$ and by $E = \C / \Lambda_{\tau}$ the respective elliptic curve. Let $\theta(u)$ be the holomorphic function satisfying
\begin{itemize}
    \item $\theta(u+1) = - \theta(u)$,
    \item $\theta(u+\tau) = - e^{-\pi i \tau} e^{-2\pi i u} \theta(u)$,
    \item $\theta(u) = 0 \Leftrightarrow u \in \mathbb{Z} + \mathbb{Z} \tau$, 
    \item $\theta'(0) = 1$.
\end{itemize}
The Fay trisecant identity holds:
\begin{align}
\begin{split}\label{eq::fay_trisecant}
    \theta(x-z) \theta(x+z) \theta(y-w) \theta(y+w) = \theta(x-y) \theta(x+y) \theta(z-w) \theta(z+w) + \\
    \theta(x-w) \theta(x+w) \theta(y-z) \theta(y+z). 
\end{split}
\end{align}
Define
\[
    \Theta (z, w) = \frac{\theta(z+w)}{\theta(z) \theta(w)}, \quad \zeta(z) = \frac{\theta'(z)}{\theta(z)}
\]
They satisfy
\[
    \Theta(z, w) = \Theta(w, z), \quad \Theta(z+1, w) = \Theta(z, w), \quad \Theta(z + \tau, w) = e^{-2\pi i w} \Theta(z, w).
\]
and 
\[
    \zeta(z+1) = \zeta(z), \quad \zeta(z+\tau) = \zeta(z) - 2\pi i.
\]
Moreover, we have 
\begin{equation}\label{eq::elliptic_residues}
    \Res_{z=0} \Theta(z, w) = 1, \quad \Res_{z=0} \zeta(z) = 1.
\end{equation}

The following is an elliptic analog of partial fraction decomposition.
\begin{Proposition}\label{prop:elliptic_partial_fraction}
    Let $Q(z)$ be a meromorphic function with simple poles at $\{r_1, \ldots, r_k\}$ modulo $\Lambda_{\tau}$ which are pairwise non-congruent modulo $\Lambda_{\tau}$. Assume it satisfies the quasi-periodicity properties
    \[
        Q(z+1) = Q(z), \quad Q(z + \tau) = e^{-2 \pi i \lambda} Q(z).
    \]
    If $\lambda \not\in \Lambda_{\tau}$, then 
    \[
        Q(z) = \sum_{i=1}^k \Res_{w=r_i} (Q(w) \rd w) \cdot \Theta(z - r_i, \lambda).
    \]
\end{Proposition}
\begin{proof}
    The difference between the both sides is a holomorphic quasi-periodic function with periods $1, e^{-2\pi i \lambda}$; since $\lambda \not\in \Lambda_{\tau}$, it should be zero.
\end{proof}

The following technical result will be used to prove the elliptic Serre relations (\hyperref[serre_relations]{EQ6}). For any $\varepsilon \in \C$, define 
\begin{equation*}
    \{ x \}_{k, \varepsilon} := \prod_{a=0}^{k-1} \theta(x + a \varepsilon)
\end{equation*}
and the respective ``elliptic quantum numbers''
\begin{equation*}
    [n]_{\varepsilon} := \frac{\theta(n \varepsilon)}{\theta(\varepsilon)}, \quad [n]_{\varepsilon} ! := \prod_{k=1}^n [k]_{\varepsilon}, \quad \elbinom{m}{k}_{\varepsilon} = \frac{[m]_{\varepsilon} ! }{[k]_{\varepsilon}! [m-k]_{\varepsilon}!}. 
\end{equation*}

\begin{Proposition}\label{prop:master_identity}
    Let $t_1, t_2, \varepsilon$ be generic parameters on $E$ and $m \geq 1$ a positive integer. Define 
    \[
        L_a (z) := \theta(t_1 - z + (a-2)\varepsilon) \theta (t_2 - z - (a+m)\varepsilon), \quad D_k (z) = \prod_{a=k-m+2}^k L_a (z).
    \]
    Let 
    \begin{equation}\label{eq::serre_k_factor}
        g^{(m)}_{k, \varepsilon} (t_1, t_2) := \theta (t_1 - t_2 + 2k \varepsilon) \frac{ \{t_1 - t_2\}_{k, \varepsilon} }{ \{t_1 - t_2 + (m+1)\varepsilon\}_{k, \varepsilon} }
    \end{equation}
    Then 
    \begin{equation}\label{eq::serre_aux_relation}
        \sum_{k=0}^m (-1)^{m-k} \elbinom{m}{k}_{\varepsilon} g^{(m)}_{k, \varepsilon} (t_1, t_2) \cdot D_k (z) \equiv 0.
    \end{equation}
    Moreover, up to a common factor, such a relation between $D_k (z)$ for $k=0, \ldots, m$ is unique for generic $z$.
\end{Proposition}
\begin{proof}
    Introduce 
    \[
        X_k = \frac{t_1 - t_2}{2} + k \varepsilon, \quad \alpha_k = \frac{t_1 + t_2}{2} - z - (k+2) \varepsilon
    \]
    for $0 \leq k \leq m$. Observe that 
    \[
        \prod_{\substack{l=0, \ldots, m \\ l \neq k}} \theta (X_k - X_l) = (-1)^{m-k} \theta(\varepsilon)^m [k]_{\varepsilon}!  [m-k]_{\varepsilon}!  
    \]
    and 
    \[
        \prod_{l \neq k} \theta(X_k + X_l) = \frac{\prod_{a=0}^m \theta(t_1 - t_2 + (k+a) \varepsilon)}{\theta(t_1 - t_2 + 2k \varepsilon)} = \frac{ \{ t_1 - t_2 + k\varepsilon \}_{m+1, \varepsilon} }{\theta(t_1 - t_2 + 2k \varepsilon)}. 
    \]
    Using 
    \[
        \{ t_1 - t_2 + k \varepsilon \}_{m+1, \varepsilon} = \{ t_1 - t_2 \}_{m+1, \varepsilon} \cdot \frac{ \{ t_1 - t_2 + (m+1)\varepsilon \}_{k, \varepsilon} }{ \{ t_1 - t_2 \}_{k, \varepsilon} },
    \]
    we deduce
    \[
        (-1)^{m-k} \elbinom{m}{k}_{\varepsilon} g^{(m)}_{k, \varepsilon} (t_1, t_2) = \frac{\theta(\varepsilon)^m [m]_{\varepsilon} ! \{ t_1 - t_2 \}_{m+1, \varepsilon}}{\prod_{l \neq k} \theta(X_k - X_l) \theta(X_k + X_l)}.
    \]
    Finally, it is not difficult to see that 
    \[
        \prod_{a=k-m+2}^k L_a (z) = \prod_{a=0}^{m-2} \theta(\alpha_a+X_k) \theta(\alpha_a-X_k). 
    \]
    Therefore, it would be enough to prove that 
    \[
        \sum_{k=0}^m \frac{\prod_{a=0}^{m-2} \theta(\alpha_a + X_k) \theta(\alpha_a - X_k)}{\prod_{l \neq k} \theta(X_k + X_l) \theta (X_k - X_l)} = 0. 
    \]
    For that, consider the auxiliary function 
    \[
        f(x) = \theta(2x) \frac{\prod_{a=0}^{m-2} \theta(x + \alpha_a) \theta (x - \alpha_a)}{\prod_{l=0}^m \theta (x+X_l) \theta (x-X_l)}. 
    \]
    We assume that $X_k$ are sufficiently generic. It is not difficult to see that this function is doubly periodic, therefore, the sum of its residues should be zero. The poles are of the form $\pm X_k$ for every $0 \leq k \leq m$, moreover, we have 
    \[
        \Res_{x=X_k} f(x) = \Res_{x=-X_k} f(x).
    \]
    Therefore, 
    \[
        \sum_{k=0}^m \Res_{x=X_k} f(x) = \sum_{k=0}^m \frac{\prod_{a=0}^{m-2} \theta(X_k + \alpha_a) \theta(X_k - \alpha_a)}{\prod_{l \neq k} \theta(X_k+X_l) \theta(X_k-X_l)} = 0.
    \]
    Up to sign, this is what we needed. 

    For uniqueness, let us show that $D_1 (z), \ldots, D_m (z)$ are linearly independent for generic $z$. For a collection of points $\vec{z}=(z_1, \ldots, z_m)$, consider the matrix $(D_i (z_j))_{i=1, \ldots, m}^{j=1, \ldots, m}$. Let us show that its determinant is non-zero for generic $\vec{z}$. Specialize $z_j = t_1 + (j-1)\varepsilon$, then $L_{j+1} (z_j) = 0$ and so $D_i (z_j) = 0$ for $i>j$. Therefore, this matrix is upper-triangular, and its diagonal values $D_i (z_i) \neq 0$ generically in $t_1, t_2, \varepsilon$, hence its determinant is non-zero at these points. Since these functions depend meromorphically on $z$, the determinant is non-zero for generic $z$.
\end{proof}

\section{Elliptic quantum groups and GKLO representation}\label{sect:elliptic_quantum_group_gklo}
In this section, we recall the definition of a representation of an elliptic quantum group from \cite[Section 2.3]{GTL2017}. Let us note right away that we will only use a restricted definition: we assume that the Cartan currents do \emph{not} depend on dynamical variables (see Section~2.6 in \emph{loc. cit.})

\subsection{Lie-theoretic data. }\label{subsect:lie_theoretic}
Let $C = (c_{ij})_{i, j \in \bI}$ be a symmetrizable Cartan matrix of finite type. We denote by $n = |I|$. Let $D=\mathrm{diag}(d_1, \ldots, d_n)$ be the standard diagonal matrix with positive integral entries such that $DC$ is symmetric. Let $(\h, \{\alpha_i\}_{i \in \bI}, \{ \alpha_i^{\vee} \}_{i \in \bI})$ be a unique realization of $C$. That is, $\h$ is a $\C$-vector space of dimension $n$ with roots $\{\alpha_i\}_{i \in \bI} \subset \h^*$ and coroots $\{\alpha^{\vee}_i \}_{i \in \bI} \subset \h$ such that $c_{ij} = \alpha_j (\alpha^{\vee}_i)$. We denote by $\{ \omega_i \}_{i \in \bI}$ and $\{ \omega^{\vee}_i \}_{i \in \bI}$ the respective fundamental weights and coweights.

Denote by $(\cdot, \cdot) \colon \h^* \otimes \h^* \rightarrow \C$ the bilinear form satisfying 
\[
    (\lambda, \alpha_i) = d_i \lambda(\alpha^{\vee}_i).
\]
Consider the lattice 
\begin{equation*}
    P^{\vee} = \{ \gamma \in \h^* | (\gamma, \alpha_i) \in \bZ \ \forall i \}. 
\end{equation*}

Let $\cA$ be an $\h$-algebra, that is, equipped with a homomorphism $\h \rightarrow \cA$. Denote by $h_{i} \in \cA$ the operators corresponding to the action of $d_i \alpha^{\vee}_i \in \h$. Let $F(\lambda)$ be any analytically meromorphic $\cA$-valued function on $\h^*$ and $\lambda_i = (\lambda, \alpha_i)$. Denote by
\begin{equation}\label{eq::normally_ordered_expansion}
    \colon F(\lambda + t h) \colon = \sum_{k_1, \ldots, k_n \geq 0} \frac{t^{|k|}}{k_1! \ldots k_n!} \frac{\partial^{|k|} F}{\partial \lambda_1^{k_1} \partial \lambda_2^{k_2} \ldots \partial \lambda_n^{k_n}} h_{1}^{k_1} \ldots h_{n}^{k_n},
\end{equation}
the normally ordered expansion, where we push all the $\h$-terms to the right; it is considered as a formal power series in $t$. We say that $F(\lambda)$ is \emph{$\cA$-integrable} if this series is the expansion of an analytically meromorphic $\cA$-valued function on $\h^* \times \C_{\hbar}$, where $\hbar \in \C_{\hbar}$.

\begin{Example}
    If $V = \bigoplus_{\mu} V_{\mu}$ is a weight $\h$-module and $\cA = \End(V)$, then 
    \[
        F(\lambda + t h)|_{V_{\mu}}  = F(\lambda + t \mu),
    \]
    hence any function is $\End(V)$-integrable. 
\end{Example}

In what follows, we will be dealing only with $\cA$-integrable functions. Quantization parameter $\hbar$ is a generic point: $\bZ \hbar \cap \Lambda_{\tau} = \{ 0 \}$. We will use the following notation:
\begin{equation*}
    \hbar_i := \hbar d_i. 
\end{equation*}

By a representation of the \emph{elliptic quantum group} $\cE_{\hbar, \tau} (\g)$ in an $\h$-algebra $\cA$ we understand a collection of $\cA$-integrable functions $\{ \xx^{\pm}_i (u, \lambda) | i = 1, \ldots, n \}$ and meromorphically invertible functions $\{ \Phi_i (u) | i = 1, \ldots, n \}$ satisfying the following axioms.

\textbf{Periodicity conditions}

\begin{enumerate}
    \item \label{phi_periodicity}$\Phi_i (u+1) = \Phi_i (u)$ and $\Phi_i (u+\tau) = e^{-2\pi \sqrt{-1} \hbar h_i} \Phi_i (u)$. 
    \item $\xx^{\pm}_i (u+1, \lambda) = \xx^{\pm}_i (u, \lambda)$ and $\xx^{\pm}_i (u+\tau, \lambda) = e^{-2\pi \sqrt{-1} \lambda_i} \xx^{\pm}_i (u, \lambda)$. 
    \item $\xx^{\pm}_i (u, \lambda + \gamma) = \xx^{\pm}_i (u, \lambda)$ for every $\gamma \in P^{\vee}$.
    \item The set of poles of $\xx^{\pm}_i (u, \lambda)$ is stable under shifts of $\Lambda_{\tau} \times (P^{\vee} + \tau P^{\vee})$. 
\end{enumerate}

\textbf{Commutation relations}

\begin{enumerate}
    \item [(EQ1)] \phantomsection \label{cartan_commute} For every $i, j \in \bI$ and $h \in \h$, we have $[h, \Phi_i (u)] = 0$ and 
    \[
        [\Phi_i (u), \Phi_j (v)] = 0.
    \]
    \item [(EQ2)] \phantomsection \label{h_action_on_gens} For every $i \in \bI$ and $h \in \h$, we have 
    \[
        [h, \xx^{\pm}_i (u, \lambda)] = \pm \alpha_i (h) \xx^{\pm}_i (u, \lambda). 
    \]
    \item [(EQ3)] \phantomsection \label{cartan_vs_signed_currents} For each $i, j \in \bI$, let $a = d_i c_{ij} / 2$. Then 
    \begin{align*}
        \Phi_i (u) \xx^{\pm}_j (v, \lambda) \Phi_i (u)^{-1} &= \\
        \frac{\theta(u-v\pm\hbar a)}{\theta(u-v\mp\hbar a)} \xx^{\pm}_j (v, \lambda \pm \hbar \alpha_i) &\pm \frac{\theta(2\hbar a) \theta(u-v\mp \hbar a - \lambda_j)}{\theta(\lambda_j) \theta(u-v\mp \hbar a)} \xx^{\pm}_j (u \mp \hbar a, \lambda \pm \hbar \alpha_i). 
    \end{align*}
    \item [(EQ4)] \phantomsection \label{signed_vs_signed} For every $i, j \in \bI$, let $a = d_i c_{ij} / 2$. Then 
    \begin{align*}
        \theta(\lambda_i+\lambda_j) \theta(u-v\mp \hbar a) \xx^{\pm}_i (u, \lambda \pm \hbar \alpha_j/2) \xx^{\pm}_j (v, \lambda \mp \hbar \alpha_i/2) \\
        - \theta(\lambda_i\pm \hbar a) \theta(u-v-\lambda_j) \xx^{\pm}_i (u, \lambda\pm \hbar \alpha_j/2) \xx^{\pm}_j (u+\lambda_i, \lambda \mp \hbar \alpha_i/2) \\ 
        - \theta(\lambda_j \mp \hbar a) \theta (u-v+\lambda_i) \xx^{\pm}_i (v+\lambda_j, \lambda\pm \hbar \alpha_j/2) \xx^{\pm}_j (v, \lambda \mp \hbar \alpha_i/2) = \\
        \theta(\lambda_i+\lambda_j) \theta(u-v\pm\hbar a) \xx^{\pm}_j (v, \lambda \pm \hbar \alpha_i/2) \xx^{\pm}_i (u, \lambda \mp \hbar \alpha_j/2) \\
        - \theta (\lambda_i \mp \hbar a) \theta(u-v-\lambda_j) \xx^{\pm}_j (u+\lambda_i, \lambda\pm \hbar \alpha_i/2) \xx^{\pm}_i (u, \lambda \mp \hbar \alpha_j/2) \\
        - \theta(\lambda_j \pm \hbar a) \theta(u-v+\lambda_i) \xx^{\pm}_j (v, \lambda \pm \hbar \alpha_i/2) \xx^{\pm}_i (v+\lambda_j, \lambda \mp \hbar \alpha_j/2).
    \end{align*}
    \label{eq4} 
    \item [(EQ5)] \phantomsection \label{pos_vs_neg} For each $i, j \in \bI$, 
    \[
        \theta(\hbar_i) :[\xx^+_i (u, \lambda^{(1)}), \xx^-_j (v, \lambda^{(2)})] \colon = \delta_{ij} \left( \Theta(u-v, \lambda^{(1)}_i) \Phi_i (v) - \Theta(u-v, -\lambda_i^{(2)}) \Phi_i (u) \right),
    \]
    where $\lambda^{(1)} + \lambda^{(2)} = \hbar (h + \alpha_i - \alpha_j)$ and $\colon \colon$ is the normally ordered expansion, see~\eqref{eq::normally_ordered_expansion}. 

    \item [(EQ6)] \phantomsection \label{serre_relations} Serre relations. \textbf{Note:} for non-simply-laced algebras, this is \emph{not} the Serre relation from \cite{GTL2017}; see Remark~\ref{remark:elliptic_serre_makes_sense} for motivation of this modification. In what follows, we use the notations of Section~\ref{sect:elliptic_functions}, in particular~\eqref{eq::serre_k_factor}.

    Let $i \neq j \in \bI$ and $m = 1 - c_{ij}$. Define $\tilde{\xx}^{\pm}_i (u, \lambda) = \theta(\lambda_i) \xx^{\pm}_i (u, \lambda)$ and 
    \begin{align}
    \begin{split}\label{eq::serre_term}
        \tilde{T}_k (u, v) = &\tilde{\xx}^{\pm}_i (u, \lambda) \ldots \tilde{\xx}^{\pm}_i (u, \lambda \mp (k-1)\hbar \alpha_i) \cdot \\
        & \xx^{\pm}_j (v + \lambda_i - \lambda_j, \lambda \mp (k-1/2) \hbar \alpha_i \mp \hbar \alpha_j /2) \cdot \\
        & \tilde{\xx}^{\pm}_i (u, \lambda \mp k\hbar \alpha_i \mp \hbar \alpha_j) \ldots \tilde{\xx}^{\pm}_i (u, \lambda \mp (m-1)\hbar \alpha_i \mp \hbar \alpha_j). 
    \end{split}
    \end{align}
    Consider the following sum:
    \begin{equation}\label{eq::serre_sum}
        \tilde{S}(u, v) = \sum_{k=0}^m (-1)^{m-k} \left[ \begin{array}{c} m \\ k \end{array} \right]_{\hbar_i} g^{(m)}_{k, \mp \hbar_i} (u+\lambda_i, v - \lambda_j + \lambda_i \mp \hbar_i (m+1)/2)  \tilde{T}_k (u, v). 
    \end{equation}
    Then the elliptic Serre relation reads: the normalized function 
    \begin{equation}\label{eq::serre_normalized_func}
        \{ u-v+\lambda_j \mp (m+1)\hbar_i / 2 \}_{m, \mp \hbar_i} \cdot \tilde{S}(u, v) 
    \end{equation}
    is holomorphic in $v$ for generic $u$ and $\lambda$.
\end{enumerate}

\subsection{Elliptic GKLO representation}
Let $\vec{a} = (a_1, \ldots, a_n) \in \bZ_{\geq 0}^n$ be a sequence of nonnegative numbers. Denote by
\[
    \cM = \cM \left( \bw_{ir} \Big| \begin{array}{c} i = 1, \ldots, n \\ r = 1, \ldots, a_i \end{array} \right)
\]
be the space of meromorphic functions. Let 
\[
    \tilde{\cA}_{\hbar} := \cM \left[ \bu_{ir}^{\pm} \Big| \begin{array}{c} i = 1, \ldots, n \\ r = 1, \ldots, a_i \end{array}  \right]
\]
be the algebra of difference operators on $\cM$:
\[
    \bu_{ir}^{\pm}  f(\bw) = f(\bw \pm \hbar_i \cdot  \epsilon_{ir}) \bu_{ir}^{\pm},
\]
where $\epsilon_{ir}$ is the corresponding unit vector.

Let $\vec{m} = (m_1, \ldots, m_n) \in \bZ^n_{\geq 0}$ be a collection of integers. We say that the pair $(\vec{a}, \vec{m})$ is \emph{balanced} if 
\begin{equation}\label{eq::balanced}
    \forall i \colon \, m_i - \sum_{j} c_{ji} a_j = 0.
\end{equation}

Let $\{ \mu_i | i \in \bI \} \subset \C$ be a collection of points; we can think about it as a parameterization of an $H$-bundle of degree 0 on $E$. Let $Z_i (z)$ be a non-zero holomorphic function satisfying
\begin{align}
\begin{split}\label{eq::quasi_period_z}
    Z_i (z+1) &= (-1)^{m_i} Z_i (z), \\
    Z_i (z+\tau) &= (-e^{-\pi \sqrt{-1} \tau} e^{-2 \pi \sqrt{-1} z})^{m_i} e^{-2\pi \sqrt{-1} \mu_i} Z_i (z).
\end{split}
\end{align}
If $m_i=0$ for some $i$, we impose $\mu_i = 0$.

The homomorphism $\h \rightarrow \tilde{\cA}_{\hbar}$ is defined by multiplication operator
\begin{equation}\label{eq::gklo_cartan_action}
    h_i := \hbar^{-1} \left(\mu_i + \sum_{j=1}^n c_{ji} \sum_{s=1}^{a_j} \bw_{js} + \hbar (\alpha_i, \beta)/2 \right),
\end{equation}
where $\beta = \sum_j a_j \alpha_j$. In particular, any meromorphic function $F(\lambda)$ is $\tilde{\cA}_{\hbar}$-integrable in the sense of Subsection~\ref{subsect:lie_theoretic}, since 
\[
    F(\lambda + t h) = F(\lambda_1 + t h_1, \ldots, \lambda_n + t h_{n}),
\]
where $h_1, \ldots, h_n$ are treated as the respective sum of variables.

Define
\begin{align*}
    W_i (z) = & \prod_{r=1}^{a_i} \theta (z - \bw_{ir}), \\
    W_{ir} (z) = & \prod_{\substack{s = 1, \ldots, a_i \\ s \neq r}} \theta (z - \bw_{is}).
\end{align*}

The following is an elliptic analog of \cite[Theorem 3.1]{GKLO2005}, see also \cite[Theorem 3.1]{GKLO2005quantum} for the trigonometric version.
\begin{Theorem}\label{thm:main} 
    Consider the assignment 
    \begin{align}
        \label{eq::phi_gklo}
        \Phi_i (z) &= Z_i (z) \frac{\prod_{j \neq i} \prod_{r=1}^{-c_{ji}} W_j (z - \hbar (\alpha_i + r \alpha_j, \alpha_j)/2)}{W_i (z) W_i (z - \hbar_i )}, \\
        \xx^+_i (z, \lambda) &= - \frac{1}{\theta(\hbar_i)}\sum_{r=1}^{a_i} \Theta (z - \bw_{ir}, \lambda_i) \frac{\prod_{j=i+1}^n \prod_{a=1}^{-c_{ji}} W_j (\bw_{ir} - \hbar (\alpha_i + a \alpha_j, \alpha_j)/2) }{W_{ir} (\bw_{ir})} \bu_{ir}^{-1}, \\
        \xx^-_i (z, \lambda) &= \frac{1}{\theta (\hbar_i)} \sum_{r=1}^{a_i} \Theta (z - \bw_{ir} - \hbar_i, \lambda_i) \times \\
        & Z_i (\bw_{ir}+\hbar_i) \frac{\prod_{j=1}^{i-1} \prod_{a=1}^{-c_{ji}} W_j (\bw_{ir} - \hbar (\alpha_i + a \alpha_j, \alpha_j)/2 + \hbar_i)}{W_{ir} (\bw_{ir})} \bu_{ir}. \nonumber
    \end{align}
    If $(\vec{a}, \vec{m})$ is balanced, then this assignment defines a representation of the elliptic quantum group $\cE_{\tau, \hbar} (\g)$ in $\tilde{\cA}_{\hbar}$. 
\end{Theorem}

\begin{Remark}\label{remark:balancing}
    It is expected that without balancing~\eqref{eq::balanced}, the same formulas for the homomorphism to elliptic difference operators should give a representation of a ``shifted elliptic quantum group'', where the shift $\mu$ is given by
    \[
        \mu = \sum_i m_i \omega^{\vee}_i - \sum_{i} a_i \alpha_i^{\vee}. 
    \]
    In principle, it is clear from the proof that all the defining relation of the elliptic quantum group are satisfied except for two:
    \begin{enumerate}
        \item (mild) The periodicity condition~\ref{phi_periodicity} for $\Phi_i (z)$. However, it is expected that the current $\Phi_i (z)$ in a shifted elliptic quantum group with shift $\mu$ should be a theta function of degree $\langle \mu , \alpha_i \rangle$, which is the case here.
        \item (serious) Equation (\hyperref[pos_vs_neg]{EQ5}) cannot hold as stated: the left-hand side is quasi-periodic, while the right-hand side is not. It follows from the proof that a possible replacement of the right-hand side is 
        \[
            \frac{\delta_{ij}}{2 \pi \sqrt{-1}} \int_{C_i} \Theta (u-z, \lambda_i^{(1)}) \Theta(v-z, \lambda_i^{(2)}) \Phi_i (z) \mathrm{d} z,
        \]
        where the contour $C_{i}$ encloses $\bw_{ir}, \bw_{ir} + \hbar_i \in \C$ for all $r$ (concrete ``representatives'' of the poles of the left-hand side) and avoids all the other poles; however, we do not know how general it is, since there is a lack of potential candidates for a representation of a shifted elliptic quantum group, even on the level of Lax matrices.
    \end{enumerate}
    Another approach would be a sheaf formulation of the shifted analog and the respective elliptic GKLO homomorphism, as the geometric picture of elliptic Coulomb branches suggests \cite[Section 4]{FMP2023}, see also a sheaf approach to unshifted elliptic quantum groups in \cite{YZ2017}.
\end{Remark}

\section{Proof of Theorem~\ref{thm:main}}\label{sect:proof_of_main}
As in \cite{GKLO2005}, introduce the following operators:
\begin{align}
\begin{split}\label{eq:chi}
    \chi_{ir} &= \frac{1}{\theta(\hbar_i)} \frac{\prod_{j=i+1}^n \prod_{k=1}^{-c_{ji}} W_j (\bw_{ir} - \hbar (\alpha_i + k \alpha_j, \alpha_j)/2) }{W_{ir} (\bw_{ir})} \bu_{ir}^{-1}, \\
    \chi'_{ir} &= \frac{1}{\theta(\hbar_i)} Z_{i} (\bw_{ir} + \hbar_i) \frac{\prod_{j=1}^{i-1} \prod_{k=1}^{-c_{ji}} W_j (\bw_{ir} - \hbar (\alpha_i + k \alpha_j, \alpha_j)/2 + \hbar_i)}{W_{ir} (\bw_{ir})} \bu_{ir},
\end{split}
\end{align}
so that 
\begin{align}
\begin{split}\label{eq::pm_currents_chi}
    \xx^+_{i} (z, \lambda) &= - \sum_{r=1}^{a_i} \Theta(z - \bw_{ir}, \lambda_i) \chi_{ir}, \\ 
    \xx^-_{i} (z, \lambda) &= \sum_{r=1}^{a_i} \chi'_{ir} \Theta(z - \bw_{ir}, \lambda_i), 
\end{split}
\end{align}
For any function $F(\vec{\bw})$, they satisfy the following relations for $(i, r) \neq (j, s)$:
\begin{align}
    \label{eq::positive_chi_commutation}
    \chi_{ir} F(\vec{w}) &= F(\vec{w} - \hbar_i \epsilon_{ir}) \chi_{ir}, \\
    \label{eq::negative_chi_commutation}
    \chi'_{ir} F(\vec{w}) &= F(\vec{w} + \hbar_i \epsilon_{ir}) \chi'_{ir}, \\
    \label{eq::rel_chi_chi}
    \theta (\bw_{ir} - \bw_{js} - \hbar (\alpha_i, \alpha_j)/2 ) \chi_{ir} \chi_{js} &= \theta (\bw_{ir} - \bw_{js} + \hbar (\alpha_i, \alpha_j)/2) \chi_{js} \chi_{ir}, \\
    \label{eq::rel_chi_prime_chi_prime}
    \chi'_{ir} \chi'_{js} \theta (\bw_{ir} - \bw_{js} + \hbar (\alpha_i, \alpha_j)/2) &= \chi'_{js} \chi'_{ir} \theta (\bw_{ir} - \bw_{js} - \hbar (\alpha_i, \alpha_j)/2 ), \\
    \label{eq::rel_chi_chi_prime_commute}
    [\chi_{ir}, \chi'_{js}] = 0, \ i \neq j, &\ [\chi_{ir}, \chi'_{is}] = 0, \ r \neq s, \\
    \label{eq::rel_chi_chi_prime}
    \chi_{ir} \chi'_{ir}  = \frac{Z_i (\bw_{ir})}{\theta(\hbar_i)^2} & \frac{\prod_{j \neq i} \prod_{a=1}^{-c_{ji}} W_{j} (\bw_{ir} - \hbar (\alpha_i + a \alpha_j, \alpha_j)/2)}{W_{ir} (\bw_{ir}) W_{ir} (\bw_{ir} - \hbar_i)}, \\
    \label{eq::rel_chi_prime_chi}
    \chi'_{ir} \chi_{ir} = \frac{Z_i (\bw_{ir} + \hbar_i)}{\theta(\hbar_i)^2} & \frac{\prod_{j \neq i} \prod_{a=1}^{-c_{ji}} W_{j} (\bw_{ir} - \hbar (\alpha_i + a \alpha_j, \alpha_j)/2 + \hbar_i)}{W_{ir} (\bw_{ir}) W_{ir} (\bw_{ir} + \hbar_i)}
\end{align}

Relations (\hyperref[cartan_commute]{EQ1}) and (\hyperref[h_action_on_gens]{EQ2}) are obvious. Let us prove the positive part of (\hyperref[cartan_vs_signed_currents]{EQ3}), the negative one can be shown similarly. Using definition~\eqref{eq::pm_currents_chi}, commutation properties~\eqref{eq::positive_chi_commutation}, and recalling the explicit form~\eqref{eq::phi_gklo} of $\Phi_i(u)$, let us equate the coefficient to the left of $\chi_{jr}$ which gives the following functional equality (recall that $a = d_i c_{ij} /2 = d_j c_{ji}/2$):
\begin{align}
\begin{split}\label{eq::eq3_chi_term_ji}
    \frac{\theta(v - \bw_{jr} + \lambda_j) \theta(u - \bw_{jr} + \hbar a)}{\theta(v - \bw_{jr}) \theta(\lambda_j) \theta(u - \bw_{jr} - \hbar a)} = \frac{\theta(u-v+\hbar a) \theta(v - \bw_{jr} + \lambda_j +2\hbar a)}{\theta(u-v-\hbar a) \theta(v-\bw_{jr}) \theta(\lambda_j+2\hbar a)} + \\
    \frac{\theta(2\hbar a) \theta (u-v-\hbar a - \lambda_j) \theta(u-\bw_{jr} + \hbar a + \lambda_j)}{\theta(\lambda_j) \theta(u-v-\hbar a) \theta(u-\bw_{jr} - \hbar a) \theta(\lambda_j+2 \hbar a)}
\end{split}
\end{align}
which holds for any $i$ and $j$. Upon clearing denominators, it follows from Fay's trisecant identity~\eqref{eq::fay_trisecant} by substituting
\begin{align*}
    x &= \frac{u+v+\lambda_j+\hbar a}{2} - \bw_{jr}, \\
    y &= \frac{u-v+\lambda_j+\hbar a}{2}, \\
    z &= \frac{v-u+\lambda_j-\hbar a}{2}, \\
    w &= \frac{v-u+\lambda_j + 3\hbar a}{2}.
\end{align*}

Let us prove (\hyperref[signed_vs_signed]{EQ4}). Assume $(i, r) \neq (j, s)$. Then using $u' = \bw_{ir}, v' = \bw_{js}$, the coefficient of the left-hand side to the left of $\chi_{ir} \chi_{js}$ is given by 
\begin{multline*}
    I(\hbar a) := \frac{\theta(\lambda_i+\lambda_j)\,\theta(u-v-\hbar a)\,\theta(u-u'+\lambda_i+\hbar a)\,\theta(v-v'+\lambda_j-\hbar a)}
    {\theta(u-u')\,\theta(\lambda_i+\hbar a)\,\theta(v-v')\,\theta(\lambda_j-\hbar a)} \\
    - \frac{\theta(u-v-\lambda_j)\,\theta(u-u'+\lambda_i+\hbar a)\,\theta(u-v'+\lambda_i+\lambda_j-\hbar a)}
    {\theta(u-u')\,\theta(u-v'+\lambda_i)\,\theta(\lambda_j-\hbar a)} \\
    - \frac{\theta(u-v+\lambda_i)\,\theta(v-u'+\lambda_i+\lambda_j+\hbar a)\,\theta(v-v'+\lambda_j-\hbar a)}
    {\theta(v-u'+\lambda_j)\,\theta(\lambda_i+\hbar a)\,\theta(v-v')}.
\end{multline*}
while the coefficient on the right-hand side in front of $\chi_{js} \chi_{ir}$ is 
\begin{multline*}
    I(-\hbar a) = \frac{\theta(\lambda_i+\lambda_j)\,\theta(u-v+\hbar a)\,\theta(v-v'+\lambda_j+\hbar a)\,\theta(u-u'+\lambda_i-\hbar a)}
    {\theta(v-v')\,\theta(\lambda_j+\hbar a)\,\theta(u-u')\,\theta(\lambda_i-\hbar a)} \\ 
    - \frac{\theta(u-v-\lambda_j)\,\theta(u-v'+\lambda_i+\lambda_j+\hbar a)\,\theta(u-u'+\lambda_i-\hbar a)}
    {\theta(u-v'+\lambda_i)\,\theta(\lambda_j+\hbar a)\,\theta(u-u')} \\
    - \frac{\theta(u-v+\lambda_i)\,\theta(v-v'+\lambda_j+\hbar a)\,\theta(v-u'+\lambda_i+\lambda_j-\hbar a)}
    {\theta(v-v')\,\theta(v-u'+\lambda_j)\,\theta(\lambda_i-\hbar a)}.
\end{multline*}
Therefore, using~\eqref{eq::rel_chi_chi}, one needs to show that 
\[
    \theta(u'-v' + \hbar a) I(\hbar a) = \theta(u'-v'- \hbar a) I(-\hbar a),
\]
which is exactly the claim in \cite[Section 6.6]{GTL2017} for $b = \hbar a$. 

If $(i, r) = (j, s)$, then the coefficient on the left-hand side of $\chi_{ir}^2$ is given by 
\begin{align*}
    \frac{\theta(2\lambda_i)\,\theta(u-v-\hbar_i)\,\theta(u-\bw_{ir}+\lambda_i+\hbar_i)\,\theta(v-\bw_{ir}+\lambda_i)}
    {\theta(u-\bw_{ir})\,\theta(\lambda_i+\hbar_i)\,\theta(v-\bw_{ir}+\hbar_i)\,\theta(\lambda_i-\hbar_i)} \\ 
    - \frac{\theta(u-v-\lambda_i)\,\theta(u-\bw_{ir}+2\lambda_i)}{\theta(u-\bw_{ir})\,\theta(\lambda_i-\hbar_i)} \\ 
    - \frac{\theta(u-v+\lambda_i)\,\theta(v-\bw_{ir}+2\lambda_i+\hbar_i)}{\theta(\lambda_i+\hbar_i)\,\theta(v-\bw_{ir}+\hbar_i)}
\end{align*}
Clearing denominators, one can use Fay's trisecant identity~\eqref{eq::fay_trisecant} with 
\begin{align*}
    x &= \frac{u-v-\hbar_i}{2} + \lambda_i, \\
    y &= \frac{u+v+\hbar_i}{2} - \bw_{ir} + \lambda_i, \\
    z &= \frac{v-u+\hbar_i}{2} + \lambda_i, \\
    w &= \frac{v-u-\hbar_i}{2}
\end{align*}
to get that the left-hand side is simply zero. Likewise, the one on the right-hand side is zero, and (\hyperref[signed_vs_signed]{EQ4}) is proven. 

Finally, let us show (\hyperref[pos_vs_neg]{EQ5}). For $i \neq j$ it is clear due to~\eqref{eq::rel_chi_chi_prime_commute}. For $i = j$, we have to assume the balancing condition~\eqref{eq::balanced}, see Remark~\ref{remark:balancing}. Recall the Cartan action by multiplication~\eqref{eq::gklo_cartan_action}. Treating the right-hand side as a function of $v$, observe that it satisfies the following quasi-periodicity properties:
\begin{align*}
    \RHS(v+1) &= \RHS(v), \\
    \RHS(v+\tau) &= e^{2\pi \sqrt{-1} (\lambda_i^{(1)} - \hbar h_i)} \RHS(v) = e^{-2\pi \sqrt{-1} \lambda^{(2)}_i} \RHS(v),
\end{align*}
same as the left-hand side. Assuming that $\lambda^{(2)}$ is generic, we can apply Proposition~\ref{prop:elliptic_partial_fraction} to deduce:
\begin{align*}
   \RHS = \sum_{r=1}^{a_i} \Theta(v-\bw_{ir}, \lambda_i^{(2)}) \Theta(u-\bw_{ir}, \lambda^{(1)}_i) \Res_{z=\bw_{ir}} \Phi_i (z) + \\
    \sum_{r=1}^{a_i} \Theta(v-\bw_{ir} - \hbar_i, \lambda_i^{(2)}) \Theta(u- \bw_{ir} - \hbar_i, \lambda^{(1)}_i) \Res_{z=\bw_{ir}+\hbar_i} \Phi_i (z).
\end{align*}
Now observe that one can rewrite~\eqref{eq::rel_chi_chi_prime} and~\eqref{eq::rel_chi_prime_chi} as 
\[
    \chi_{ir} \chi'_{ir} = - \frac{1}{\theta(\hbar_i)} \Res_{z=\bw_{ir}} \Phi_i(z), \quad \chi'_{ir} \chi_{ir} = \frac{1}{\theta(\hbar_i)} \Res_{z=\bw_{ir}+\hbar_i} \Phi_i(z).
\]
Then the relation follows from the explicit ansatz~\eqref{eq::pm_currents_chi}. 

The elliptic Serre relation~(\hyperref[serre_relations]{EQ6}) is proven in Appendix~\ref{sect:serre_attempt}.

\section{Comparison with Poisson structure on Feigin-Odesskii moduli space}\label{sect:poisson}
In this section, we compute the Poisson structure on Feigin-Odesskii moduli spaces introduced in \cite{FO1995}; we will use the definition from \cite[Section 6]{FMP2023}. We extend the calculations of \emph{loc. cit.} for the simply-laced case to an arbitrary finite type. In Theorem~\ref{thm:poisson}, we compare it with the classical limit of the elliptic GKLO homomorphism of Section~\ref{sect:elliptic_quantum_group_gklo}.

In what follows, for convenience of notations, we will consider pullbacks of all the bundles along the universal cover $\C \rightarrow E$ and their trivializations; some lifts of points will be assumed. Certainly, all the constructions can be defined without it. 

\subsection{Lie-theoretic data.}\label{subsect:lie_theoretic_fo}
Let $G$ be a simply connected algebraic group over $\C$ with $B$ a Borel subgroup and $H \subset B$ the maximal torus; we assign the respective Lie-theoretic data from Subsection~\ref{subsect:lie_theoretic}. Choose an invariant bilinear form on $\g$ extending the one we considered in Subsection~\ref{subsect:lie_theoretic}. Let $e_{\alpha}$ be root vectors normalized by $(e_{\alpha}, e_{\beta}) = \delta_{\alpha, -\beta}$ and $\{y_k\} \subset \h$ an orthonormal basis. For the Chevalley generators $[e_i, f_i] = \alpha_i^{\vee}$, we have $(e_i, f_i) = d_i^{-1}$.

Denote by $V^{\mu}$ the irreducible $\g$-module with highest weight $\mu$. For $\mu = \omega_i$ a fundamental weight, we denote by $v_i \in V^{\omega_i}$ the highest-weight vector. We need the following facts about its weight spaces $V^{\omega_i}[\mu]$:
\begin{itemize}
    \item $V^{\omega_i}[\omega_i] = \mathrm{span}(v_i)$ and $V^{\omega_i}[\omega_i-\alpha_i] = \mathrm{span}(f_i v_i)$, moreover $e_i f_i v_i = v_i$;
    \item $V^{\omega_i}[\omega_i-2\alpha_i]=V^{\omega_i}[\omega_i-\alpha_j] = 0$ for $j \neq i$;
    \item $V^{\omega_i}[\omega_i-\alpha_i-\alpha_j]$ is spanned by $f_j f_i v_i$ so that 
    \[
        e_j f_j f_i v_i = - c_{ji} f_i v_i, \quad e_i f_j f_i v_i = 0.
    \]
\end{itemize}

\subsection{Feigin-Odesskii moduli space}
Consider the following data:
\begin{enumerate}
    \item A \emph{regular} $H$-bundle $\cK_H$ of degree 0: that is, we require that for every root $\alpha$, the respective line bundle $\cK^{\alpha}_H$ is non-trivial. We will parameterize it by $\lambda \in \h^*$, so that a meromorphic section $\sigma_{\mu} (z)$ of $\cK_H^{\mu}$ for a weight $\mu$ has the following quasi-periodic properties:
    \[
        \sigma_{\mu} (z+1) = \sigma_{\mu} (z), \quad \sigma_{\mu} (z+\tau) = e^{2\pi i (\lambda, \mu)} \sigma_{\mu} (z)
    \]
    Those correspond to dynamical variables of Section~\ref{sect:elliptic_quantum_group_gklo}.
    \item An $H$-bundle $\cL_H$ of degree $(-\sum_i a_i \alpha^{\vee}_i)$. We require that $a_i \geq 1$ for every $i$.
\end{enumerate}
Define 
\[
    \cF := \mathrm{Ind}_H^G \cK_H.
\]
The respective adjoint bundle $\g_{\cF}$ decomposes as 
\[
    \g_{\cF} = \h_{\cF} \oplus \bigoplus_{\alpha} \g^{\alpha}_{\lambda}, \quad \h_{\cF} = \h \otimes \cO_E,
\]
where a section $\sigma_{\alpha}(z)$ of $\g^{\alpha}_{\lambda}$ satisfies
\begin{align}
\begin{split}\label{eq::root_sections}
    \sigma_{\alpha} (z + 1) &= \sigma_{\alpha} (z), \\ 
    \sigma_{\alpha} (z+\tau) &= e^{2 \pi i (\lambda, \alpha)} \sigma_{\alpha} (z).
\end{split}
\end{align}

Following \cite[Section 6.3]{FMP2023}, consider the (derived) \emph{Feigin-Odesskii moduli space} 
\[
    M^{\der} := M^{\der} (\mathrm{Ind}_H^G \cK_H, \cL_H)
\]
of $B$-structures $\varphi$ on $\cF_G$ equipped with an isomorphism $\mathrm{Ind}_B^H \varphi \cong \cL_H$; see \cite[(6.1.1)]{FMP2023} for the precise definition. In particular, we quotient by $\mathrm{Aut} (\cF_G) \times \mathrm{Aut}(\cL_H)$. We use the Pl\"{u}cker description of Borel structures determined by embeddings $\cL_H^{\mu} \rightarrow \cV^{\mu}_{\cF}$ satisfying Pl\"{u}cker relations; here $\cV^{\mu}_{\cF}$ is the vector bundle associated to the irreducible representation $V^{\mu}$ and $\cF_G$. For fundamental weights, let us denote
\begin{equation}\label{eq::b_structure_weight_components}
    \varphi_i (u) = s_i (u) v_i + t_i (u) f_i v_i + \sum_{j \neq i} p^{(j)}_i (u) f_j f_i v_i +  \ldots,
\end{equation}
where $\ldots$ means components of lower weights; here $s_i (u) \in \Gamma (E, \cL_H^{-\omega_i} \otimes \cK_H^{\omega_i})$ and $t_i (u) \in \Gamma (E, \cL_H^{-\omega_i} \otimes \cK_H^{\omega_i-\alpha_i})$. For the rest of the section, we will consider an open non-derived locus $\mrM$ where $s_i (u) \not\equiv 0$, the zeros of \emph{all} $s_i (u)$ are disjoint, and $t_i (u) \not\equiv 0$.

Denote by $\fb_{\varphi}, \fn_{\varphi}, \h_{\varphi} := \fb_{\varphi} / \fn_{\varphi}$ the vector bundles induced from the $B$-bundle $\varphi$ and the respective adjoint representations. We have an exact sequence 
\begin{equation}\label{eq::exact_sequence}
    0 \rightarrow \fb_{\varphi} \rightarrow \g_{\cF} \oplus \h_{\varphi} \rightarrow \fb^{\vee}_{\varphi} \rightarrow 0 
\end{equation}
defined on local sections by 
\[
    \xi \mapsto (\xi, \bar{\xi}), \quad (X, H) \mapsto [X] - H,
\]
where we identify $\fb^{\vee}_{\varphi} \cong \g_{\cF} / \fn_{\varphi}$ and $\bar{\xi}$ is the class in $\h_{\varphi} = \fb_{\varphi} / \fn_{\varphi}$. Then the tangent complex is
\[
    T_{\varphi} M^{\der} = [R\Gamma (E, \fb_{\varphi} [1]) \rightarrow \tau_{\geq 0} R\Gamma (E, \g_{\cF}[1] \oplus \h_{\varphi}[1])]
\]
where $\tau$ is the truncation; using~\eqref{eq::exact_sequence}, one can also write it as 
\begin{equation}\label{eq::tangent_complex_v2}
    T_{\varphi} M^{\der} = [\tau_{\leq 0} R\Gamma (E, \g_{\cF} \oplus \h_{\varphi}) \rightarrow R\Gamma (E, \fb^{\vee}_{\varphi})].
\end{equation}
Clearly, the Serre duality gives a perfect pairing between the right-hand sides, and this is the Feigin-Odesskii symplectic structure. Equivalently, the Poisson bivector is defined using the differential $d_2$ of the second page of hypercohomology spectral sequence of the complex $\fn_{\varphi} \rightarrow \g_{\cF} \rightarrow \g_{\cF} / \fb_{\varphi}$. In this section, we compute it explicitly in natural coordinates; our approach is similar to \cite{FKMM1999}. 

In what follows, we denote by $\h_{\cF} \subset \g_{\cF}$ the subbundle corresponding to the embedding $\h \subset \g$ (recall that $\cF$ is induced from an $H$-bundle). 

\begin{Lemma}
    Let $\varphi \in \mrM$.
    \begin{enumerate}
        \item We have 
        \[
            H^0(\fb_{\varphi}) = 0, \quad H^1 (\fb^{\vee}_{\varphi}) = 0, \quad \dim\, H^0 (\fb^{\vee}_{\varphi}) = 2|a|,
        \]
        where $|a| = \sum_i a_i$.
        \item We can identify 
        \begin{equation}\label{eq::tangent_space}
            T_{\varphi} \mrM \cong H^0 (\fb^{\vee}_{\varphi}) / H^0 (\h_{\cF} \oplus \h_{\varphi}), \quad H^0 (\h_{\cF} \oplus \h_{\varphi}) = \h \oplus \h.
        \end{equation}
        and 
        \begin{equation}\label{eq::cotangent_space}
            T^*_{\varphi} \mrM \cong \ker (H^1 (\fb_{\varphi}) \rightarrow H^1 (\g_{\cF} \oplus \h_{\varphi})). 
        \end{equation}
        \item The Poisson bivector is given by $\Pi = \delta^{-1} \colon T^*_{\varphi} \mrM \rightarrow T_{\varphi} \mrM$, where $\delta^{-1}$ is the inverse of the connecting homomorphism $H^0 (\fb^{\vee}_{\varphi}) \rightarrow H^1 (\fb_{\varphi})$ (after appropriate restriction to the quotient and the kernel). 
    \end{enumerate}
\end{Lemma}
\begin{proof}
    Observe that $\g_{\cF} = \h \otimes \cO_E \oplus \bigoplus_{\alpha \in \Delta} \cK_H^{\alpha}$, therefore, $H^0 (\g_{\cF}) = \h$. Therefore, under the injective map $H^0 (\fb_{\varphi}) \rightarrow H^0 (\g_{\cF})$, a non-zero section of $\fb_{\varphi}$ would land in $\h$, which contradicts the assumption $t_i (u) \not\equiv 0$ due to additional weight components. Equality $H^1 (\fb^{\vee}_{\varphi}) = 0$ follows from the Serre duality. Observe that $\fb_{\varphi}^{\vee} \cong \g_{\cF} / \fn_{\varphi}$ and, using the Riemann-Roch theorem,
    \[
        \dim(H^0 (\g_{\cF} / \fn_{\varphi})) = \deg (\g_{\cF} / \fn_{\varphi}) = - \deg(\fn_{\varphi}) = \langle 2 \rho, \sum_{i} a_i \alpha^{\vee}_i \rangle = 2|a|. 
    \]

    The second part of the lemma for $T_{\varphi} \mrM$ follows by considering 0-th cohomology of the complex~\eqref{eq::tangent_complex_v2} and observing that $H^0 (\g_{\cF}) = H^0 (\h_{\cF})$. The formula for $T^*_{\varphi} \mrM$ follows from Serre duality.

    The third part of the lemma is similar to \cite[Lemma 1]{FKMM1999} and can be reduced to $d_2$ of the hypercohomology spectral sequence of~\eqref{eq::exact_sequence}. The result follows by a standard diagram chase. 
\end{proof}

Let $x_1, \ldots, x_k \in E$ be a collection of points. Consider the cover of $E$ by $U_0 = E \backslash \{x_1, \ldots, x_k\}$ and $U_i = D_i$ small (or formal) discs around $x_i$. In particular, for any sheaf $\mathcal{G}$ on $E$, we treat an element $a \in H^1 (\mathcal{G})$ as a section of $\mathcal{G}$ over the union of formal punctured discs $\mathring{D}_{x_1} \coprod \ldots \coprod \mathring{D}_{x_k}$.

Somewhat abusing notation, we denote by the same letter $\xi_i$ an element of $\fb_{\varphi} |_{x_i} \subset \g_{\cF}|_{x_i}$ (recall the trivialization assumption) and a local section of $\fb_{\varphi}$ on a small disc around $x_i$ whose value at $x_i$ is equal to $\xi_i$; we hope it will not lead to any confusion. Denote by 
\[
    H^1 (\mathfrak{b}_{\varphi}) \ni [\vec{\xi}]_{\vec{x}} := \sum_{i=1}^k \frac{\xi_i}{u - x_i}
\]
(in particular, note that this class does not depend on the chosen section as long as its value at $x_i$ is $\xi_i$). Also, denote by $\xi_i = \xi_i^{\h} + \sum_{\alpha \in \Delta} \xi_i^{\alpha}$ the root decomposition of $\xi_i$ in $\g$ and by $\bar{\xi_i} \in (\fb_{\varphi}/ \fn_{\varphi})|_{x_i} \cong \h_{\varphi}|_{x_i}$. Observe that the class $[\vec{\xi}]_{\vec{x}}$ lies in~\eqref{eq::cotangent_space} if and only if 
\begin{equation}\label{eq::sum_of_cartan_res_zero}
    \sum_i \xi_i^{\h} = 0 \quad \mathrm{and} \quad \sum_i \bar{\xi_i} = 0.
\end{equation}
Consider Felder's dynamical $r$-matrix \cite{Felder1995}:
\begin{equation*}
    r(u, \lambda) = \zeta(u) \sum_k y_k \otimes y_k + \sum_{\alpha \in \Delta} \Theta(u,  -\lambda_{\alpha}) e_{\alpha} \otimes e_{-\alpha}
\end{equation*}
in the notations of Subsection~\ref{subsect:lie_theoretic_fo}. We treat it as a map $\g \rightarrow \g$ given by 
\[
    \xi \mapsto r(u, \lambda) \xi := \zeta(u) \xi^{\h} + \sum_{\alpha \in \Delta} \Theta(u, -\lambda_{\alpha}) \xi^{\alpha},
\]
where $\lambda_{\alpha} = (\lambda, \alpha)$. In what follows, we identify $\fb^{\vee}_{\varphi} \cong \g_{\cF} / \fn_{\varphi}$.
\begin{Proposition}\label{prop:poisson_bivector_explicitly}
    Let $[\vec{\xi}]_{\vec{x}}$ satisfy~\eqref{eq::sum_of_cartan_res_zero}. The Poisson bivector $\Pi$ is given by 
    \[
        [\vec{\xi}]_{\vec{x}} \mapsto \vec{\xi} (u) := -\sum_i [r(u-x_i, \lambda) \xi_i - \zeta(u - x_i) \bar{\xi_i}] \in H^0 (\g_{\cF} / \fn_{\varphi}) / H^0 (\h_{\cF} \oplus \h_{\varphi}). 
    \]
\end{Proposition}
\begin{proof}
    First, observe that the image does give a section of $H^0 (\g_{\cF}/\fn_{\varphi})$. Indeed, the quasi-periodicity properties~\eqref{eq::root_sections} are satisfied provided~\eqref{eq::sum_of_cartan_res_zero} and we have 
    \[
        \Res_{u=x_i} \vec{\xi}(u) = -[\xi_i^{\h} + \sum_{\alpha} \xi_i^{\alpha}] + \bar{\xi_i} = -[\xi_i] + \bar{\xi_i} \equiv 0\ \mathrm{mod}\, \fn_{\varphi}|_{x_i},
    \]
    so that it is indeed a holomorphic section. Therefore, we just need to check that $\delta(\vec{\xi}(u)) = [\vec{\xi}]_{\vec{x}}$. We use the Cech cover $U_0, U_1, \ldots, U_k$ as before and lift this section as 
    \begin{align*}
        \Gamma(U_0, \g_{\cF} \oplus \h_{\varphi}) & \ni -\sum_j \bigl(r(u-x_j, \lambda)\xi_j,\ \zeta(u-x_j) \bar{\xi_j}\bigr), \\
        \Gamma(U_i, \g_{\cF} \oplus \h_{\varphi}) & \ni \left( \frac{\xi_i}{u - x_i},\ \frac{\bar{\xi_i}}{u-x_i}\right) - \sum_j \bigl(r(u-x_j, \lambda) \xi_j,\ \zeta(u-x_j) \bar{\xi_j}\bigr).
    \end{align*}
    Their difference on intersections by definition represents the class $[\vec{\xi}]_{\vec{x}} \in H^1 (\fb_{\varphi})$ and lies in the kernel by condition~\eqref{eq::sum_of_cartan_res_zero}, as required. 
\end{proof}

In what follows, we will compute the Poisson structure in terms of $\varphi_i (u)$ in~\eqref{eq::b_structure_weight_components}. Let $\eta_a \in (V^{\omega_{i_a}})^*$ for $a=1, \ldots, k$ be a collection of dual vectors. A vector $\xi_a \in \fb_{\varphi}|_{x_a}$ is uniquely defined by the following condition:
\[
    \forall X \in \g\colon \langle \eta_a, X \varphi_{i_a} (x_a) \rangle = (\xi_a, X).
\]
Let $[\vec{\eta}]_{\vec{x}} := [\vec{\xi}]_{\vec{x}} \in H^1 (\fb_{\varphi})$. 

The following lemma follows from~\eqref{eq::sum_of_cartan_res_zero} and Proposition~\ref{prop:poisson_bivector_explicitly}. 
\begin{Lemma}\label{lm:poisson_through_phi}
    \begin{enumerate}
        \item The class $[\vec{\eta}]_{\vec{x}}$ lies in~\eqref{eq::cotangent_space} if and only if 
        \begin{equation}\label{eq::constraint_etas}
            \sum_{a=1}^k \langle \eta_a, \varphi_{i_a} (x_a)\rangle \omega_{i_a} = 0, \quad \sum_{a=1}^k \langle \eta_a, h \varphi_{i_a} (x_a) \rangle = 0, \ h \in \h.
        \end{equation}
        The respective pairing with $X \in T_{\varphi} \mrM = H^0 (\g_{\cF} / \fn_{\varphi}) / H^0 (\h_{\cF} \oplus \h_{\varphi})$ is given by 
        \begin{equation}\label{eq::eta_pairing}
            \langle [\vec{\eta}]_{\vec{x}}, X \rangle = \sum_{a=1}^k \langle \eta_a, X(x_a) \varphi_{i_a} (x_a) \rangle.
        \end{equation}
        \item The Poisson bivector $\Pi$ can be expressed as 
        \[
            \Pi ([\vec{\eta}]_{\vec{x}}) \cdot \varphi_j (u) = - \sum_{a=1}^k \langle \mathrm{id} \otimes \eta_a, \br_{j, i_a} (u-x_a, \lambda) \varphi_j(u) \otimes \varphi_{i_a} (x_a)\rangle,
        \]
        where $\br_{ij} (z,\lambda) = r(z, \lambda) - \zeta (z) (\omega_i, \omega_j)$ when acting on $V^{\omega_i} \otimes V^{\omega_j}$. 
        \item Assume we have two collection of points $\vec{x} = (x_1, \ldots, x_k)$ and $\vec{x'} = (x'_1, \ldots x'_l)$, such that $x_a \neq x'_b$ for all $a,b$, and two collection of dual vector $\vec{\eta}=(\eta_1, \ldots, \eta_k)$ and $\vec{\eta'} = (\eta'_1, \ldots, \eta'_l)$ with $\eta_a \in (V^{\omega_{i_a}})^*$ and $\eta'_b \in (V^{\omega_{j_b}})^*$ satisfying~\eqref{eq::constraint_etas}. Then 
        \begin{equation}\label{eq::poisson_etas}
            \{ [\vec{\eta}]_{\vec{x}}, [\vec{\eta'}]_{\vec{x'}} \} = - \sum_{a, b} \langle \eta_a \otimes \eta'_b, \br_{i_a, j_b} (x_a - x'_b, \lambda) (\varphi_{i_a} (x_a) \otimes \varphi_{j_b} (x'_b)) \rangle. 
        \end{equation}
    \end{enumerate}
\end{Lemma}

\begin{Remark}
    The last formula is similar to \cite[Remark 1]{FKMM1999}.
\end{Remark}

Denote by $v^{0}_i = v_i, v^{1}_i = f_i v_i$ and by $\psi^{ab}_{ij}(u, v)$ the coefficient in front of $v^{(a)}_i \otimes v^{(b)}_j \in V^{\omega_i} \otimes V^{\omega_j}$ of $-\br_{ij} (u-v, \lambda) \varphi_i (u) \otimes \varphi_j (v)$. The following follows by weight spaces description of Subsection~\ref{subsect:lie_theoretic_fo}.
\begin{Proposition}\label{prop:poisson_matrix_coefficients}
    We have 
    \begin{align}
        \label{eq::psi00}
        \psi^{00}_{ij} (u, v) &= 0, \\
        \label{eq::psi10}
        \psi^{10}_{ij} (u, v) &= -\delta_{ij} d_i (\Theta(u-v, \lambda_i) s_i (u) t_i (v) - \zeta (u-v) t_i (u) s_i (v)), \\
        \label{eq::psi01}
        \psi^{01}_{ij} (u, v) &= -\delta_{ij} d_i (\Theta(u-v, -\lambda_i) t_i (u) s_i (v) - \zeta(u-v) s_i (u) t_i (v)), \\
        \label{eq::psi11_ij}
        \psi^{11}_{ij} (u, v) &= -(\alpha_i, \alpha_j) \zeta (u-v) t_i (u) t_j (v) + \\ 
        & (\alpha_i, \alpha_j) [\Theta(u-v, \lambda_i) s_i(u) p^{(i)}_j (v) + \Theta(u-v, -\lambda_j) p^{(j)}_i (u) s_j (v)], i \neq j, \nonumber\\
        \label{eq::psi11_ii}
        \psi^{11}_{ii} (u, v) &= 0.
    \end{align}
\end{Proposition}

\subsection{Relation to elliptic GKLO map.} Let $w_{i1}, \ldots, w_{i, a_i}$ be the zeros of $s_i (u)$. Introduce 
\[
    y_{ir} = t_i (w_{ir}), \quad \kappa_{ir} = \Res_{u=w_{ir}} \frac{t_i (u)}{s_i (u)} \rd u = \frac{y_{ir}}{s'_i (w_{ir})}.
\]
so that 
\begin{equation}\label{eq::kappa_vs_ts}
    \frac{t_i (u)}{s_i (u)} = \sum_{r=1}^{a_i} \Theta(u-w_{ir}, \lambda_i) \kappa_{ir} 
\end{equation}
for generic $\lambda$ by Proposition~\ref{prop:elliptic_partial_fraction}. We consider an open subset of $\mrM$ where $w_{ir} \neq w_{js}$ for any $(i, r) \neq (j, s)$ and all $y_{ir} \neq 0$. As in \cite{FMP2023}, the sums $\sum_{r=1}^{a_i} w_{ir}$ are fixed, since both $\cL_H$ and $\cK_H$ are, and only ratios $\kappa_{ir}/\kappa_{is}$ (and $y_{ir}/y_{is}$) are defined, since we quotient out by automorphisms (recall the definition \cite[(6.1.1)]{FMP2023}). Fixing a reference index $s_i$ for each $i$, both sets of functions 
\[
    \left\{ w_{ir}, y_{ir}/y_{i, s_i} \Big| \begin{array}{c} i = 1, \ldots, n \\ r = 1, \ldots, a_i \end{array} \right\}, \quad \left\{ w_{ir}, \kappa_{ir}/\kappa_{i, s_i} \Big| \begin{array}{c} i = 1, \ldots, n \\ r = 1, \ldots, a_i \end{array} \right\}
\]
subject to $\sum_{r=1}^{a_i} \bw_{ir} = \mathrm{const}$ define \'{e}tale coordinates on the open subset of $\mrM$. 

To represent their differentials in terms of~\eqref{eq::cotangent_space}, consider the set of points 
\[
    \vec{w} = \left\{ w_{ir} \Big| \begin{array}{c} i=1, \ldots, n \\ r = 1, \ldots, a_i \end{array} \right\}
\]
For a collection $\vec{\eta} = (\eta_{ir})$, consider the respective class $[\vec{\eta}]_{\vec{w}} \in H^1 (\fb_{\varphi})$ as in Lemma~\ref{lm:poisson_through_phi}. In what follows, we denote by $\rd$ the differential of coordinates on $\mrM$.
\begin{Lemma}\label{eq::differential_coordinates_h1_classes}
    The differential $\rd w_{ir}$ is represented by 
    \[
        \eta_{js} = \begin{cases}
            -v_i^* / s'_i (w_{ir}), \ (i, r) = (j, s), \\
            0, \ \mathrm{otherwise}. 
        \end{cases}
    \]
    The differential $\rd y_{ir}$ is represented by 
    \[
        \eta_{js} = \begin{cases}
            (f_i v_i)^* - \frac{t'_i (w_{ir})}{s'_i (w_{ir})} v_i^*, \ (j,s) = (i,r), \\ 
            0, \ \mathrm{otherwise}
        \end{cases}
    \]
\end{Lemma}
\begin{proof}
    Along a tangent vector $X$ in~\eqref{eq::tangent_space}, we have 
    \[
        \langle (\rd s_i) (u), X \rangle = \langle v_i^*, X(u) \varphi_i (u) \rangle. 
    \]
    Differentiating $s_i (w_{ir}) = 0$, we obtain 
    \[
        (\rd s_i) (w_{ir}) = - s'_i (w_{ir}) \rd w_{ir}. 
    \]
    Therefore, 
    \[
        \langle \rd w_{ir}, X \rangle = \left\langle - \frac{v_i^*}{s'_i (w_{ir})}, X(w_{ir}) \varphi_i (w_{ir}) \right\rangle,
    \]
    implying the first part by~\eqref{eq::eta_pairing}. The second part of the lemma follows by 
    \[
        \langle (\rd t_i) (u), X \rangle = \langle (f_i v_i)^*, X(u) \varphi_i (u) \rangle
    \]
    and $\rd y_{ir} = (\rd t_i) (w_{ir}) + t'_i (w_{ir}) \rd w_{ir}$.
\end{proof}

\begin{Remark}
    Differential $\rd y_{ir}$ by itself is not defined on $\mrM$; instead, one can take 
    \[
        \rd \log (y_{ir} / y_{i, s_i}) = \rd y_{ir} / y_{ir} - \rd y_{i, s_i} / y_{i, s_i}
    \]
    for some reference index $s_i$. However, it will be convenient to use it for Theorem~\ref{thm:poisson}. 
\end{Remark}

Let  
\[
    \zeta_{ir, js} = \begin{cases}
        \zeta(w_{ir} - w_{js}), \ (i, r) \neq (j, s), \\
        0, \ (i, r) = (j, s).
    \end{cases}
\]

\begin{Theorem}\label{thm:poisson}
    The Poisson bracket on $\mrM$ in coordinates $w_{ir}, \kappa_{ir}$ is given by 
    \begin{align*}
        \{ w_{ir}, w_{js}\} &= 0, \\
        \left\{ \frac{\kappa_{ir}}{\kappa_{ir'}}, w_{js} \right\} &= \delta_{ij} (\delta_{rs} - \delta_{r's}) d_i \frac{\kappa_{ir}}{\kappa_{ir'}}, \\
        \left\{ \frac{\kappa_{ir}}{\kappa_{ir'}}, \frac{\kappa_{js}}{\kappa_{js'}} \right\} &= (\alpha_i, \alpha_j) (-\zeta_{ir, js} + \zeta_{ir, js'} + \zeta_{ir', js} - \zeta_{ir', js'}) \frac{\kappa_{ir}}{\kappa_{ir'}} \frac{\kappa_{js}}{\kappa_{js'}}
    \end{align*}
    In particular, identifying the classical limit of $\bw_{ir}$ with $w_{ir}$ and $\chi'_{ir} / \chi'_{ir'}$ with $\kappa_{ir} / \kappa_{ir'}$ from the elliptic GKLO homomorphism of Theorem~\ref{thm:main}, the classical limit of the formulas~\eqref{eq::negative_chi_commutation},~\eqref{eq::rel_chi_prime_chi_prime} gives the Poisson brackets above.
\end{Theorem}
\begin{proof}
    We use~\eqref{eq::poisson_etas}, Proposition~\ref{prop:poisson_matrix_coefficients} and Lemma~\ref{eq::differential_coordinates_h1_classes}. 
    \begin{itemize}
        \item $\{w_{ir}, w_{js}\}$ for $(i,r) \neq (j,s)$: it follows from~\eqref{eq::psi00} that $\{w_{ir}, w_{js}\} = 0$.
        \item $\{w_{ir}, y_{js}\}$ for $(i,r) \neq (j,s)$: it follows from~\eqref{eq::psi01} and~\eqref{eq::psi00} that 
        \begin{align*}
             \{w_{ir}, y_{js}\} = - \frac{1}{s'_i (w_{ir})} \psi^{01}_{ij} (w_{ir}, w_{js}) + \frac{t'_j(w_{js})}{s'_i (w_{ir}) s'_j (w_{js})} \psi^{00}_{ij} (w_{ir}, w_{js}) =  0, 
        \end{align*}
        since $s_i (w_{ir}) = s_i (w_{is}) = 0$.
        \item $\{ y_{ir}, y_{js} \}$ for $i \neq j$: the only non-zero contribution is from~\eqref{eq::psi11_ij}
        \begin{align*}
            \{ y_{ir}, y_{js} \} = \psi^{11}_{ij} (w_{ir}, w_{js}) = - (\alpha_i, \alpha_j) t_i (w_{ir}) t_j (w_{js}) \zeta (w_{ir} - w_{js}) = \\ 
            - (\alpha_i, \alpha_j) \zeta(w_{ir} - w_{js}) y_{ir} y_{js}.
        \end{align*}
        \item $\{ y_{ir}, y_{is} \}$ for $r \neq s$: all contributions give $\{y_{ir}, y_{is}\}=0$.
        \item $\{ w_{ir}, y_{ir} \}$: it is given by the limit
        \begin{align*}
            \{ w_{ir}, y_{ir} \} &= -\frac{1}{s'_i (w_{ir})} \lim_{u \rightarrow w_{ir}} \psi^{01}_{ii} (u, w_{ir}) = \\ 
            - & d_i  t_i (w_{ir}) \lim_{u \rightarrow w_{ir}} \zeta (u-w_{ir}) \frac{s_i (u)}{s'_i (w_{ir})} = - d_i t_i (w_{ir}) = - d_i y_{ir}. 
        \end{align*}
    \end{itemize}
    The formulas in the statement of the theorem follow by $y_{ir} = s'_i (w_{ir}) \kappa_{ir}$.
\end{proof}

\appendix

\section{Proof of elliptic Serre relation}\label{sect:serre_attempt}
In what follows, we prove only the negative version of the elliptic Serre relation; the positive one can be shown similarly. 

Recall the sum~\eqref{eq::serre_sum} of terms~\eqref{eq::serre_term}; in this case of the elliptic GKLO homomorphism, it is enough to prove that the residues at the poles of the current 
\begin{align*}
    \xx^-_j (v + \lambda_i - \lambda_j, \lambda + (k-1/2) \hbar \alpha_i + \hbar \alpha_j / 2) = \\
    \sum_{s=1}^{a_j} \Theta (v+\lambda_i-\lambda_j - \bw_{js} - \hbar_j, \lambda_j + (k-1/2) \hbar_i c_{ij} + \hbar_j) \cdot \chi'_{js}. 
\end{align*}
vanish. In what follows, we always put functions to the left of difference operators. In particular, consider the pole 
\[
    v_s := \bw_{js} + \hbar_j + \lambda_j - \lambda_i 
\]
(in principle, one needs to consider all its $\Lambda_{\tau}$-shifts, but the respective residues are related in an obvious way). By the properties of $\Theta$, the corresponding residue of $\tilde{T}_k (u, v)$ is 
\begin{equation}\label{eq::residue_t_k}
    \Res_{v=v_s} \tilde{T}_{k} (u, v) = \prod_{a=0}^{k-1} \tilde{\xx}^-_i (u, \lambda + a \hbar \alpha_i) \cdot \chi'_{js} \cdot \prod_{a=k}^{m-1} \tilde{\xx}^-_i (u, \lambda + a \hbar \alpha_i + \hbar \alpha_j). 
\end{equation}

Let $(r_1, \ldots, r_m) \in \{1, \ldots, a_i \}^m$ be the set of indices. Let us sort them:
\begin{align*}
    \{r_1, \ldots, r_m \} &= \{ s_1, \ldots, s_m \}, \\ 
     \underbrace{s_1 = \ldots = s_{k_1}}_{k_1} < \underbrace{s_{k_1+1} = \ldots = s_{k_1+k_2}}_{k_2} < &\dots < \underbrace{s_{k_1+\ldots+k_{l-1}+1} = \ldots = s_m}_{k_l}. 
\end{align*}
(here $\{ \cdot \}$ means multiset, that is, with repetitions). Define the following coordinates:
\[
    Y_a = \bw_{i, s_a} + \hbar_i | \{ b < a | s_b = s_a \} |. 
\]
For the index $(r_1, \ldots, r_m)$ itself, consider the following subset of permutations:
\begin{equation}\label{eq::special_permutations}
    \mathcal{R} = \{ \rho \in S_m | \rho^{-1} (i) < \rho^{-1} (i+1)\ \mathrm{if} \ s_i = s_{i+1} \}.
\end{equation}
It can be identified with left cosets $(S_{k_1} \times \ldots \times S_{k_l}) \backslash S_m$. Let $\rho \in \mathcal{R}$ be a unique permutation satisfying 
\[
    Y_{\rho(a)} = \bw_{i, r_a} + \hbar_i | \{ b < a | r_b = r_a \} | .
\]
In particular, we have $r_{a} = s_{\rho(a)}$ for $1 \leq a \leq m$.

In what follows, we will compute the coefficient of~\eqref{eq::residue_t_k} to the left of $\chi'_{i, s_1} \ldots \chi'_{i, s_m} \chi'_{js}$. Observe that the only terms contributing to it are of the form 
\begin{equation}\label{eq::sum_chi_terms}
    \sum_{\rho \in \mathcal{R}} f^{(k)}_{\rho} (Y_1, \ldots, Y_m, u, \lambda) \cdot \chi'_{i, s_{\rho(1)}} \ldots \chi'_{i, s_{\rho(k)}} \chi'_{js} \chi'_{i, s_{\rho(k+1)}} \ldots \chi'_{i, s_{\rho(m)}}
\end{equation}
for some functions $f^{(k)}_{\rho} (Y_1, \ldots, Y_m, u, \lambda)$ and permutations $\rho$ as above.

In what follows, let us introduce some notations. Let $x = (x_1, \ldots, x_m)$. Denote by 
\begin{align*}
    v_+ &= \bw_{js} + \hbar_j - \hbar_i - \hbar_i c_{ij}/2 = v_s + \lambda_i - \lambda_j + \hbar_i \frac{m-3}{2}, \\
    v_- &= \bw_{js} + \hbar_j - \hbar_i + \hbar_i c_{ij} / 2 = v_s + \lambda_i - \lambda_j - \hbar_i \frac{m+1}{2},
\end{align*}
and let 
\begin{align}
\begin{split}\label{eq::auxiliary_functions}
    B(x_1, \ldots, x_m, u) &= \prod_{a=1}^m \theta (u - x_a - \hbar_i) \theta (v_- - x_a), \\
    \nu^{(k)}_a (z) &= \begin{cases}
        \theta (u + \lambda_i - z + (2a-3)\hbar_i) \theta(v_- - z), \ a \leq k, \\
        \theta (u + \lambda_i - z + (2a-3)\hbar_i + \hbar_i c_{ij}) \theta(v_+ - z), \ a > k, 
    \end{cases}  \\
    V (x_1, \ldots, x_m) &= \prod_{a < b} \theta (x_a - x_b - \hbar_i).
\end{split}
\end{align}

\begin{Proposition}\label{prop:explicit_coeff}
    \begin{enumerate}
        \item The $\rho$-term in~\eqref{eq::sum_chi_terms} is equal to 
        \[
            h^{(k)}_{\rho} (Y, u, \lambda) \chi'_{i, s_1} \ldots \chi'_{i, s_m} \chi'_{js},
        \]
        where 
        \[
            h^{(k)}_{\rho} (Y, u, \lambda) = \frac{1}{V(Y) B(Y, u)} \cdot \left( (-1)^{\rho} V(Y_{\rho(1)}, \ldots, Y_{\rho(m)}) \prod_{a=1}^m \nu^{(k)}_a (Y_{\rho(a)}) \right).
        \]
        \item The total coefficient to the left of $\chi'_{i, s_1} \ldots \chi'_{i, s_m} \chi'_{js}$ is equal to 
        \[
            \frac{1}{V(Y) B(Y, u)} \sum_{\sigma \in S_m} (-1)^{\sigma} V(Y_{\sigma(1)}, \ldots, Y_{\sigma(m)}) \prod_{a=1}^m \nu^{(k)}_a (Y_{\sigma(a)}). 
        \]
    \end{enumerate}
\end{Proposition}
\begin{proof}
    By definition, the $\rho$-term in~~\eqref{eq::residue_t_k} is 
    \begin{align*}
        \prod_{a=1}^k \left( \frac{\theta(u - \bw_{i, s_{\rho(a)}} + \lambda_i + (2a-3) \hbar_i)}{\theta(u - \bw_{i, s_{\rho(a)}} - \hbar_i)}  \chi'_{i, s_{\rho(a)}} \right) \cdot \chi'_{js} \cdot \\
        \prod_{a=k+1}^m \left( \frac{\theta(u - \bw_{i, s_{\rho(a)}} + \lambda_i + (2a-3)\hbar_i + \hbar_i c_{ij})}{\theta(u - \bw_{i, s_{\rho(a)}} - \hbar_i)} \chi'_{i, s_{\rho(a)}}\right)
    \end{align*}
    Pushing all the difference operators $\{ \chi'_{i, s_{\rho(a)}} \}$ and $\chi'_{js}$ to the right, we obtain
    \begin{align*}
        \left(\prod_{a=1}^k \frac{\theta(u - Y_{\rho(a)} + \lambda_i + (2a-3) \hbar_i)}{\theta(u - Y_{\rho(a)} - \hbar_i)} \right) \cdot \left(\prod_{a=k+1}^m \frac{\theta(u - Y_{\rho(a)} + \lambda_i + (2a-3) \hbar_i + \hbar_i c_{ij})}{\theta(u - Y_{\rho(a)} - \hbar_i)} \right) \cdot \\
        \chi'_{i, s_{\rho(1)}}  \ldots \chi'_{i, s_{\rho(k)}} \chi'_{js} \chi'_{i, s_{\rho(k+1)}} \ldots \chi'_{i, s_{\rho(m)}}. 
    \end{align*}
    Pushing $\chi'_{js}$ to the right and using relation~\eqref{eq::rel_chi_prime_chi_prime}, we get 
    \begin{align*}
        \chi'_{i, s_{\rho(1)}}  \ldots \chi'_{i, s_{\rho(k)}} \chi'_{js} \chi'_{i, s_{\rho(k+1)}} \ldots \chi'_{i, s_{\rho(m)}} = \\
         \prod_{a=k+1}^m \frac{\theta(Y_{\rho(a)} - \bw_{js} + \hbar_i - \hbar_j + \hbar_i c_{ij}/2)}{\theta(Y_{\rho(a)} - \bw_{js} + \hbar_i - \hbar_j - \hbar_i c_{ij}/2)} \chi'_{i, s_{\rho(1)}} \ldots \chi'_{i, s_{\rho(m)}} \chi'_{js}. 
    \end{align*}
    Using relation~\eqref{eq::rel_chi_prime_chi_prime} again, it is not difficult to see that 
    \begin{align*}
        \chi'_{i, s_{\rho(1)}} \ldots \chi'_{i, s_{\rho(m)}} = (-1)^{\rho} \frac{V(Y_{\rho(1)}, \ldots, Y_{\rho(m)})}{V(Y_1, \ldots, Y_m)} \chi'_{i, s_1} \ldots \chi'_{i, s_m}
    \end{align*}
    Combining the factors altogether, we obtain that the $\rho$-coefficient to the left of sorted $\chi'_{i, s_1} \ldots \chi'_{i, s_m}$ is 
    \begin{align*}
        (-1)^{\rho}  \left(\prod_{a=1}^k \frac{\theta(u - Y_{\rho(a)} + \lambda_i + (2a-3) \hbar_i)}{\theta(u - Y_{\rho(a)} - \hbar_i)} \right) \cdot \left(\prod_{a=k+1}^m \frac{\theta(u - Y_{\rho(a)} + \lambda_i + (2a-3) \hbar_i + \hbar_i c_{ij})}{\theta(u - Y_{\rho(a)} - \hbar_i)} \right) \cdot \\
        \prod_{a=k+1}^m \frac{\theta(Y_{\rho(a)} - \bw_{js} + \hbar_i - \hbar_j + \hbar_i c_{ij}/2)}{\theta(Y_{\rho(a)} - \bw_{js} + \hbar_i - \hbar_j - \hbar_i c_{ij}/2)} \cdot \\
        \frac{V(Y_{\rho(1)}, \ldots , Y_{\rho(m)})}{V(Y_1, \ldots, Y_m)};
    \end{align*}
    using the auxiliary functions~\eqref{eq::auxiliary_functions}, we obtain that the coefficient is indeed equal to $h^{(k)}_{\rho} (Y, u, \lambda)$. 

    For the second part, let $\sigma \not\in \mathcal{R}$ be a non-trivial element. By definition~\eqref{eq::special_permutations} of $\mathcal{R}$, it is clear that $V(Y_{\sigma(1)}, \ldots, Y_{\sigma(m)}) = 0$. Therefore, the sum over all permutations reduces to the sum over $\mathcal{R}$.
\end{proof}

Now consider the full sum~\eqref{eq::serre_sum} in the elliptic Serre relation. Define 
\begin{align}
\begin{split}\label{eq::master_term}
    F(x_1, \ldots, x_m) &= \\
    \sum_{k=0}^m (-1)^{m-k} \left[ \begin{array}{c} m \\ k \end{array} \right]_{\hbar_i} & g^{(m)}_{k, \hbar_i} (u+\lambda_i, v_s - \lambda_j + \lambda_i + \hbar_i (m+1)/2) V(x_1, \ldots, x_m) \prod_{a=1}^m \nu^{(k)}_a (x_a)
\end{split}
\end{align}
and the master-function 
\begin{equation}\label{eq::master_function}
    \bF (x_1, \ldots, x_m) = \sum_{\sigma \in S_m} (-1)^{\sigma} F(x_{\sigma(1)}, \ldots, x_{\sigma(m)}). 
\end{equation}
In the elliptic GKLO representation, the coefficient of the residue of~\eqref{eq::serre_sum} at $v=v_s$ in front of $\chi'_{i, s_1} \ldots \chi'_{i, s_m} \chi'_{js}$ is equal to 
\[
    \frac{1}{V(Y) B(Y, u)} \bF (Y_1, \ldots, Y_m)
\]
by Proposition~\ref{prop:explicit_coeff}. Therefore, it would be enough to prove the following.
\begin{Proposition}\label{prop:master_function_zero}
    We have $\bF (x_1, \ldots, x_m) = 0$ for any $x_1, \ldots, x_m$. 
\end{Proposition}
\begin{proof}
    Observe that $\bF(x_1, \ldots, x_m)$ is an entire function. Moreover, if we denote by 
    \[
        \kappa = u + \lambda_i + v_- + (m-2) \hbar_i,
    \]
    we also have 
    \begin{align*}
        F(x_1, \ldots, x_a + 1, \ldots, x_m) &= (-1)^{m+1} F(x_1, \ldots x_m), \\ 
        F(x_1, \ldots, x_a + \tau, \ldots, x_m) &= e^{2\pi \sqrt{-1} (\sum_{b \neq a} x_b + \kappa)} \cdot (-1)^{m+1} e^{-\pi \sqrt{-1} (m+1) \tau}  e^{-2\pi \sqrt{-1} (m+1) x_a}  \cdot \\
        F(x_1, \ldots, x_m),
    \end{align*}
    as a consequence, the same quasi-periodicity hold for the master function as well:
    \begin{align*}
        \bF(x_1, \ldots, x_a + 1, \ldots, x_m) &= (-1)^{m+1} \bF(x_1, \ldots x_m), \\ 
        \bF(x_1, \ldots, x_a + \tau, \ldots, x_m) &= e^{2\pi \sqrt{-1} (\sum_{b \neq a} x_b + \kappa)} \cdot (-1)^{m+1} e^{-\pi \sqrt{-1} (m+1) \tau}  e^{-2\pi \sqrt{-1} (m+1) x_a}  \cdot \\
        & \bF(x_1, \ldots, x_m),
    \end{align*}
    Let 
    \[
        G(x_1, \ldots, x_m) = \frac{\bF(x_1, \ldots, x_m)}{\prod_{i<j} \theta(x_i - x_j)}.
    \]
    Since $\bF$ is anti-symmetric, this is an entire symmetric function in variables $x_1, \ldots, x_m$ satisfying 
    \begin{align*}
        G(x_1, \ldots, x_a+1, \ldots, x_m) &= G(x_1, \ldots, x_m), \\
        G(x_1, \ldots, x_a+\tau, \ldots, x_m) & = e^{-2 \pi \sqrt{-1} \tau} e^{-4\pi \sqrt{-1} x_a} e^{2\pi \sqrt{-1} \kappa} G(x_1, \ldots, x_m). 
    \end{align*}

    We will need the following result.
    \begin{Lemma}\label{lm:string_to_general}
        If $G(x_1, x_1 + \hbar_i, \ldots, x_1 + (m-1) \hbar_i) = 0$ for any $x_1$ and generic $\hbar$, then $G \equiv 0$.
    \end{Lemma}
    \begin{proof}
        Denote by $V_2 (\kappa)$ the space of theta-functions $f(z)$ satisfying 
    \[
        f(z+1) = f(z), \quad f(z+\tau) = e^{-2\pi \sqrt{-1} \tau} e^{-4\pi \sqrt{-1} z} e^{2\pi \sqrt{-1} \kappa} f(z).
    \]
    It has dimension 2, and we can choose a basis of the form 
    \[
        f_1 (z) = \theta(z - \kappa/2 - a) \theta(z - \kappa/2 + a), \quad f_2 (z) = \theta(z - \kappa/2 - b) \theta(z - \kappa/2 + b)
    \]
    for any generic constants $a, b$. Function $G$ belongs to the $m$-th symmetric power of $V_2 (\kappa)$ and can be represented as a certain symmetrization
    \begin{align*}
        G(x_1, \ldots, x_m) &= \sum_{k=0}^m \alpha_k \cdot e_k(x_1, \ldots, x_m), \\ 
         e_k(x_1, \ldots, x_m) & := \mathrm{Sym}_{x_1, \ldots, x_m} \left(\prod_{i=1}^k f_1 (x_i) \cdot \prod_{j=k+1}^m f_2 (x_j) \right)
    \end{align*}
    Choose generic points $z_0, \ldots, z_m$ and consider the matrix whose $(a, b)$-entry is
    \[
        e_b (z_a, z_a + \hbar_i, \ldots, z_a + (m-1)\hbar_i).
    \] 
    For $\hbar=0$, it is a Vandermonde-like matrix, hence is invertible for generic $z_0, \ldots, z_m$. Therefore, it is invertible for generic $\hbar$, and so the equation 
    \[
        G(x_1, x_1 + \hbar_i, \ldots, x_1 + (m-1) \hbar_i) = \sum_{k=0}^m \alpha_k e_k (x_1, \ldots, x_1 + (m-1) \hbar_i) = 0 
    \]
    implies that all $\alpha_k = 0$ for generic $\hbar$. Since those depend meromorphically on $\hbar$, we get that $\alpha_k = 0$ for all $\hbar$, hence $G \equiv 0$ as required.
    \end{proof}
    
    Let us show that 
    \[
        \bF(x_1, x_1 + \hbar_i, \ldots, x_1 + (m-1)\hbar_i) = 0,
    \]
    consequently, we will also have $G(x_1, x_1 + \hbar_i, \ldots, x_1 + (m-1)\hbar_i) = 0$ for generic $\hbar$. Denote by $Y_a := x_1 + (a-1) \hbar_i$. Observe that for any non-trivial permutation $\sigma$, we have 
    \[
        V(Y_{\sigma(1)}, \ldots, Y_{\sigma(m)}) = 0.
    \]
    Therefore, the only surviving term in $\bF(Y_1, \ldots, Y_m)$, which we normalize by $V(Y_1, \ldots, Y_m)$, is 
    \begin{align}
    \begin{split}\label{eq::rolling_window}
        \frac{\bF (Y_1, \ldots, Y_m)}{V(Y_1, \ldots, Y_m)} &= \frac{F(Y_1, \ldots, Y_m)}{V(Y_1, \ldots, Y_m)} = \\
        \sum_{k=0}^m (-1)^{m-k} \left[ \begin{array}{c} m \\ k \end{array} \right]_{\hbar_i}  &  g^{(m)}_{k, \hbar_i} (u+\lambda_i, v_s - \lambda_j + \lambda_i + \hbar_i (m+1)/2)  \prod_{a=1}^{m} \nu^{(k)}_a (Y_a). 
    \end{split}
    \end{align}
    Let 
    \begin{align*}
        t_1 &= u + \lambda_i, \\ 
        t_2 &= v_s-\lambda_j+\lambda_i+(m+1)\hbar_i/2, \\
        z &= x_1 = Y_1.
    \end{align*}
    With these notations and the ones from Proposition~\ref{prop:master_identity}, formula~\eqref{eq::rolling_window} becomes
    \begin{equation}\label{eq::proof_master_identity}
        \frac{\bF (Y_1, \ldots, Y_m)}{V(Y_1, \ldots, Y_m)} = L_1 (z) \sum_{k=0}^{m} (-1)^{m-k} \elbinom{m}{k}_{\hbar_i} g^{(m)}_{k, \hbar_i} (t_1, t_2) \prod_{a=k-m+2}^k L_a(z),
    \end{equation}
    which is zero by the same proposition. Therefore,
    \[
        \bF (x_1, x_1 + \hbar_i, \ldots, x_1 + (m-1)\hbar_i) = 0,
    \]
    and so $G(x_1, \ldots, x_1 + (m-1) \hbar_i) = 0$. By Lemma~\ref{lm:string_to_general}, we have $G \equiv 0$, hence $\bF(x_1, \ldots, x_m) = 0$ as required. 
\end{proof}

\begin{Remark}\label{remark:elliptic_serre_makes_sense}
    For simply-laced types, the version (\hyperref[serre_relations]{EQ6}) of the elliptic Serre relation for negative currents is equivalent to the one in \cite[Appendix A]{GTL2017}. Recall that the latter requires that the function $S(u, v)$ of \cite[(A.1)]{GTL2017} does not have poles in $v$. We have
    \[
        \tilde{S}(u, v) = \theta(u-v) \frac{\theta(u-v+\lambda_j - (m+1)\hbar/2)}{\theta(u-v+\lambda_j + (m+1)\hbar/2)} S(u, v),
    \]
    for $m=1$ and $m=2$. Therefore, the normalized function~\eqref{eq::serre_normalized_func} has the same poles as $S(u, v)$ except for possibly $u=v$, but the latter cannot be the sole pole of $S(u, v)$ since it is doubly periodic in $v$.

    It follows from the proof that the elliptic Serre relation is equivalent to the relation~\eqref{eq::serre_aux_relation} from Proposition~\ref{prop:master_identity}. By the same proposition, such a relation is unique, and one can see that the factors in \cite[Appendix A]{GTL2017} are not propotional to $g^{(m)}_{k, \hbar_i} (t_1, t_2)$ in non-simply-laced types. That was the motivation for the choice of (\hyperref[serre_relations]{EQ6}) in this paper and that is why we are inclined to believe that the elliptic Serre relation (\hyperref[serre_relations]{EQ6}) is reasonable.
\end{Remark}

\printbibliography

\end{document}